\documentclass[11pt]{amsart}
\usepackage{amsmath,amsthm,amssymb,fullpage}
\usepackage{paralist}
\usepackage{hyperref}

\newcommand{\bC}{\mathbb{C}}
\newcommand{\bD}{\mathbb{D}}
\newcommand{\bP}{\mathbb{P}}
\newcommand{\bN}{\mathbb{N}}
\newcommand{\bZ}{\mathbb{Z}}
\newcommand{\bR}{\mathbb{R}}
\newcommand{\bQ}{\mathbb{Q}}
\newcommand{\Id}{\mathrm{Id}}
\newcommand{\FS}{\operatorname{FS}}
\newcommand{\rd}{\mathrm{d}}
\newcommand{\ind}{\mathbf{1}}
\newcommand{\cC}{\mathcal{C}}
\DeclareMathOperator{\diam}{diam}
\DeclareMathOperator{\dist}{dist}
\DeclareMathOperator{\Crit}{Crit}
\DeclareMathOperator{\Lip}{Lip}
\DeclareMathOperator{\PGL}{PGL}
\theoremstyle{plain}
\newtheorem{mainth}{Theorem}
\newtheorem{maincoro}{Corollary}

\theoremstyle{remark}

\newtheorem*{acknowledgement}{Acknowledgement}

\numberwithin{equation}{section}
\makeatletter
\@namedef{subjclassname@2020}{\textup{2020} Mathematics Subject Classification}
\makeatother

\begin{document}
\title[The Brjuno terms for singular domains]{The Brjuno terms for Siegel disks and Herman rings of rational functions}
\author{Y\^usuke Okuyama}
\address{Division of Mathematics, Kyoto Institute of Technology, Sakyo-ku, Kyoto 606-8585 JAPAN}
\email{okuyama@kit.ac.jp}
\keywords{Brjuno series, Brjuno condition, rotation numbers, Siegel disks, Herman rings, rational function, Green functions, Robin constants}
\subjclass[2020]{Primary 37F50; Secondary 30C55, 30D05, 37F10}
\date{\today}

\begin{abstract}
For a Siegel disk or Herman ring fixed by a rational function of degree $>1$,
we use Green functions on nested domains to estimate the terms of the Brjuno series
by successive differences of Robin constants at a common pole and a summable error.
As a consequence, we show that the rotation number of a Siegel disk or Herman ring
of a rational function of degree $>1$ satisfies the Brjuno condition.
\end{abstract}
\maketitle

\section{Introduction}
\label{sec:intro}

For every $\alpha\in\bR\setminus\bQ$, 
let $[a_0,a_1,\ldots]$ be the ordinary continued fraction expansion of $\alpha$,
and for every $j\in\bN\cup\{0\}$, the rational number
$[a_0,a_1,\ldots,a_j]=p_j/q_j$, $p_j\in\bZ$, $q_j\in\bN$, and $\gcd(p_j,q_j)=1$,
is called the $j$th convergent of $\alpha$. For every $j\in\bN$,
\begin{gather}
 q_{j+1}=a_{j+1}q_j+q_{j-1}>q_j \quad\text{and}\quad |q_j\alpha-p_j|<\frac{1}{q_{j+1}}\label{eq:convergents}
\end{gather}
(see, e.g., \cite[Appendix C]{Milnor}).
For a rational function $f\in\bC(z)$ on $\bP^1$ of degree $d>1$, the Fatou set $F(f)$ of $f$ is the set of all $z\in\bP^1$ such that the family $\{f^n:n\in\bN\}$ 
as selfmaps of $\bP^1$ equipped with the Fubini-Study metric 
is normal on some neighborhood of $z$, and is totally invariant under $f$.
A Fatou component $D$ of $f$ is a component of $F(f)$.
For every Fatou component $D$ of $f$, $f(D)$ is a Fatou component of $f$,
$f:D\to f(D)$ is proper, and $f^{-1}(D)$ is a union of Fatou components of $f$.
A Fatou component $D$ of $f$ is said to be cyclic under $f$ if $f^q(D)=D$ for some $q\in\bN$, and the least such $q$ is called the exact period of $D$ under $f$.
Such a cyclic Fatou component $D$ of $f$ is a singular domain of $f$ if 
the first return map $f^q:D\to D$ is univalent,
and is indeed a Siegel disk or a Herman ring of $f$, i.e., 
$f^q:D\to D$ is conformally conjugate to
the rotation $w\mapsto e^{2\pi i\alpha}w$, $\alpha\in\bR\setminus\bQ$, on the open unit disk or 
on an open round annulus centered at $0$ of finite modulus in $\bC$, respectively; 
$\alpha$ is called the rotation number of the first return map $f^q\colon D\to D$ or, in short, of $f$ on $D$. The Brjuno series associated to $f^q:D\to D$ or for the rotation number $\alpha$ is
\begin{gather}
 \sum_{j=1}^\infty\frac{\log q_{j+1}}{q_j},\label{eq:Bseries}
\end{gather}
where for every $j\in\bN$, $q_j$ is the denominator of 
the $j$th convergent of the rotation number $\alpha$;
when $D$ is a Herman ring, we choose $\alpha$ in $(0,1/2)$.

We denote by $\Crit(f)$ the set of all critical points of $f$ in $\bP^1$.
Set
\begin{gather*}
 R(f):=\#\bigl(f(\Crit(f))\bigr).
\end{gather*}
For every $n\in\bN$,
\begin{gather*}
 R(f^n)=\#\biggl(\bigcup_{k=1}^nf^k(\Crit(f))\biggr)
 \le\sum_{k=1}^n\#\bigl(f^k(\Crit(f))\bigr)\le nR(f).
\end{gather*}
For every $a\in\bC$ and every $r>0$, 
set $\bD_r(a):=\{z\in\bC:|z-a|<r\}$, and then $\bD_r:=\bD_r(0)$ and $\bD:=\bD_1$.

Suppose now that a singular domain $D$ of $f$ having the exact period $q$ 
and the rotation number $\alpha$ is fixed by $f$, i.e., $q=1$.
Replacing $f$ with a $\PGL(2,\bC)$-conjugation of $f$ if necessary, 
we assume with no loss of generality that there are a component $D_{-1}$ of $f^{-1}(D)\setminus D$, $R>1$, $z_0\in D$, and $r\in(0,1)$ such that
\begin{gather*}
 K_R:=\bP^1\setminus\bD_R
 \Subset D_{-1}\setminus\overline{\bigcup_{\ell\in\bN}f^\ell\bigl(\Crit(f)\bigr)}\quad\text{and}\quad \overline{\bD}_r(z_0)\setminus\{z_0\}
 \subset D\setminus\overline{\bigcup_{\ell\in\bN}f^\ell\bigl(\Crit(f)\cup\{\infty\}\bigr)}.
\end{gather*}
Set $Z_0:=K_R\cup f^{-1}(K_R)$ and, for every $j\in\bN$,
\begin{gather*}
 Z_j:=\bigcup_{k=0}^{\lfloor q_j^{1/4}\rfloor-\lfloor q_{j-1}^{1/4}\rfloor}f^{-k}(Z_{j-1})
 =\bigcup_{k=0}^{\lfloor q_j^{1/4}\rfloor}f^{-k}(K_R)
\subset\bP^1\setminus D.
\end{gather*}
For every $j\in\bN\cup\{0\}$, let $g_{Z_j}$ be the generalized Green function on $\bP^1$ for $Z_j$ with pole $z_0$ and $\gamma_j$ the Robin constant for $g_{Z_j}$, so that
$g_{Z_j}$ is continuous on $\bP^1\setminus\{z_0\}$ and vanishes on $Z_j$ and that
\begin{gather*}
\gamma_j=\lim_{z\to z_0}\Bigl(g_{Z_j}(z)-\frac{1}{2\pi}\log\frac{1}{|z-z_0|}\Bigr).
\end{gather*}

Our principal result is estimating the terms of the Brjuno series
by the successive differences of the Robin constants $\gamma_j$.

\begin{mainth}\label{th:increment}
For every rational function $f\in\bC(z)$ on $\bP^1$ of degree $>1$ and 
every singular domain $D$ of $f$ fixed by $f$, under the above normalization,
there is $C_2>0$ such that for every $j\in\bN$, the $j$th term of the 
Brjuno series \eqref{eq:Bseries} associated to $f:D\to D$ is estimated as
\begin{gather}
 \frac{\log q_{j+1}}{4q_j}
 \le\frac{\log(2q_j)}{q_j}
 +4^4\pi\frac{R(f^{q_j})}{q_j}(\gamma_j-\gamma_{j+1})+C_2q_j^{-1/3}.\label{eq:increment}
\end{gather}
\end{mainth}

As an application, we obtain the necessity of the Brjuno condition,
i.e., the convergence of the Brjuno series, for the first return maps
on singular domains of rational functions.

\begin{maincoro}\label{th:rotation}
For every rational function $f\in\bC(z)$ on $\bP^1$ of degree $>1$ and every Siegel disk or Herman ring $D$ of $f$ having the rotation number $\alpha\in\bR\setminus\bQ$ and the exact period $q$, 
the Brjuno sum \eqref{eq:Bseries} associated to $f^q:D\to D$ converges:
\begin{gather}
 \sum_{j=1}^\infty\frac{\log q_{j+1}}{q_j}<\infty.\label{eq:Brjuno}
\end{gather}
\end{maincoro}

\begin{proof}
We apply Theorem \ref{th:increment} to $f^q$ and $D$.
For every $j\in\bN$, we have
\begin{gather*}
 \frac{R(f^{qq_j})}{q_j}=\frac{R((f^q)^{q_j})}{q_j}\le\frac{q_jR(f^q)}{q_j}=R(f^q).
\end{gather*}
By \eqref{eq:convergents}, $q_{j+2}\ge q_{j+1}+q_j\ge 2q_j>0$, so that 
$\sum_{j=1}^\infty q_j^{-1/3}<\infty$ and $\sum_{j=1}^\infty\log(2q_j)/q_j<\infty$.

Hence also by \eqref{eq:increment} and the estimate \eqref{eq:robin}, which is by
the monotonicity of the Green functions, we have
\begin{multline*}
 \frac{1}{4}\sum_{j=1}^\infty\frac{\log q_{j+1}}{q_j}
 \le
\sum_{j=1}^\infty\frac{\log(2q_j)}{q_j}
 +4^4\pi\sum_{j=1}^\infty\frac{R(f^{qq_j})}{q_j}(\gamma_j-\gamma_{j+1})
 +C_2\sum_{j=1}^\infty q_j^{-1/3}\\
 \le
\sum_{j=1}^\infty\frac{\log(2q_j)}{q_j}
 +4^4\pi R(f^q)\biggl(\gamma_1-\lim_{j\to\infty}\gamma_j\biggr)
 +C_2\sum_{j=1}^\infty q_j^{-1/3}\\
 \le
\sum_{j=1}^\infty\frac{\log(2q_j)}{q_j}
 +4^4\pi R(f^q)\cdot\frac{1}{2\pi}\log\frac{2R}{r}
 +C_2\sum_{j=1}^\infty q_j^{-1/3}<\infty,
\end{multline*}
and the proof of \eqref{eq:Brjuno} is complete.
\end{proof}

Corollary \ref{th:rotation} extends Yoccoz's result on the Brjuno condition for invariant (i.e., $q=1$) Siegel disks of quadratic polynomials
\cite[Chapitre II, \S 1.8, Th\'eor\`eme, part 1, p.~63]{YoccozPetit}
(see also \cite[Partie I, \S 5.2, Th\'eor\`eme 5.2, p.~39]{Cheritat})
to Siegel disks and Herman rings of any periods for rational functions on $\bP^1$
of degree $>1$. We do not need to reduce Herman rings to Siegel disks
by quasiconformal surgery. For a historical account and what was ever known before 
on the Diophantine-type conditions related to Siegel disks, Herman rings, 
and also Cremer cycles of rational functions, see \cite[Sections 8 and 12]{Milnor} and, e.g., \cite{okuyamaNSC}.

In Section \ref{sec:estimates}, we prepare integral estimates
for the proximity function $f^n-\Id$ between $f^n$ and the identity function $\Id$
by integration by parts and change of variables.
In Section \ref{sec:rotation}, we obtain integral estimates for the Green functions $g_{Z_j}$
and establish local proximity estimates between $f^{q_j}$ and $\Id$.
In Section 4, we combine these estimates with Fatou's finiteness theorem
to show Theorem \ref{th:increment}.

\section{Auxiliary integral estimates}\label{sec:estimates}

We denote by $\omega_{\FS}$ the Fubini-Study area form
on $\bP^1=\bC\sqcup\{\infty\}$ of total mass $1$ associated to the
Fubini-Study metric $s_{\FS}$ on $\bP^1$,
by $m_1$ (resp.\ $m_2$) the $1$(resp.\ $2$)-dimensional Lebesgue measures on $\bR$ 
(resp.\ on $\bC\cong\bR^2$,
$x=\Re z,y=\Im z$); more concretely, $s_{\FS}=|\rd z|/(\sqrt{\pi}(1+|z|^2))$ and
$\omega_{\FS}(z)=m_2(z)/(\pi(1+|z|^2)^2)$.
The symbols $\dist_{\FS}$ and $\diam_{\FS}$ denote
the distance between two subsets in $\bP^1$ and the diameter of a subset in $\bP^1$,
respectively, in the metric $s_{\FS}$.
Recall the definition of Euclidean disks $\bD_r(a)$, $\bD_r$, and $\bD$ in Section \ref{sec:intro}.
Similarly, for any $a\in\bC$ and any $0<r<R$,
set $A(a,r,R):=\bD_R(a)\setminus\overline{\bD_r(a)}$, and then
$A(r,R):=A(0,r,R)$ for any $0<r<R$.
For every $x\in\bR$, set $x_+:=\max\{x,0\}$,
and for every $x>0$, set $\log^+x:=(\log x)_+$.

By the Green theorem, for any bounded domain $\Omega$ in $\bC$ having piecewise smooth positively oriented boundary
and any Lipschitz $\bC$-valued functions $\phi,\psi$ on $\overline{\Omega}$, 
\begin{multline}
 \frac{1}{2i}\int_{\partial\Omega}\phi\psi\,\rd z
 =\frac{1}{2i}\int_\Omega\rd(\phi\psi\,\rd z)
 =\frac{1}{2i}\int_\Omega\partial_{\overline{z}}(\phi\psi)\,\rd\overline{z}\wedge\rd z\\
 =\int_\Omega\partial_{\overline{z}}(\phi\psi)\,m_2
 =\int_\Omega\phi\,\partial_{\overline{z}}\psi\,m_2+\int_\Omega\psi\,\partial_{\overline{z}}\phi\,m_2.\label{eq:byparts}
\end{multline}
For every locally Lipschitz $\bR$-valued function $\psi$ on $\bC\cong\bR^2$,
we have $2\partial_{\overline{z}}\psi=\partial_x\psi+i\partial_y\psi=\overline{2\partial_z\psi}$ $m_2$-a.e., where $z=x+iy$.

For every bounded open subset $\Omega$ of $\bC$ and every $\bR$-valued harmonic function $g$
on a neighborhood of $\overline{\Omega}$, we have
$2|\partial_{\overline{z}}g|\cdot\partial_{\overline{z}}(|\partial_{\overline{z}}g|)
 =\partial_{\overline{z}}(|\partial_{\overline{z}}g|^2)
 =\partial_{\overline{z}}\bigl((\partial_{\overline{z}}g)\overline{\partial_{\overline{z}}g}\bigr)
 =(\partial_{\overline{z}}^2g)\overline{\partial_{\overline{z}}g}
 +(\partial_{\overline{z}}g)\overline{\partial_z(\partial_{\overline{z}}g)}
 =(\partial_{\overline{z}}^2g)\overline{\partial_{\overline{z}}g}$
on $\Omega\cap\{\partial_{\overline{z}}g\ne 0\}$.
Since $\partial_{\overline{z}}g=\overline{\partial_z g}$ is antiholomorphic on $\Omega$, on each component of $\Omega$,
$\partial_{\overline{z}}g$ either vanishes identically or has only isolated zeros.
On every component where $\partial_{\overline{z}}g\equiv 0$, both $|2\partial_{\overline{z}}g|$ and $2\partial_{\overline{z}}^2g$ vanish identically. Hence we also have
\begin{gather}
 2\bigl|\partial_{\overline{z}}(|2\partial_{\overline{z}}g|)\bigr|\le |2\partial_{\overline{z}}^2g|
 \quad m_2\text{-a.e.\ on }\Omega.\label{eq:partial}
\end{gather}

For any $\sigma<\tau$ in $\bR$, let us prepare three auxiliary Lipschitz functions
$u_{\sigma,\tau},U_{\sigma,\tau},W_{\sigma,\tau}$ on $\bP^1$ so that
for every $w\in\bC\setminus\{0\}$, 
\begin{gather*}
 u_{\sigma,\tau}(w)=\min\{\tau-\sigma,(\tau-\log|w|)_+\}=\begin{cases}
  \tau-\sigma&\text{if }|w|\le e^\sigma,\\
  \tau-\log|w|&\text{if }w\in A(e^\sigma,e^\tau),\\
  0&\text{if }|w|\ge e^\tau
 \end{cases},\\
 U_{\sigma,\tau}(w)=\frac{2}{\overline{w}}\int_0^{|w|}\ind_{(e^\sigma,e^\tau)}(r)\rd r
=\begin{cases}
  0&\text{if }|w|\le e^\sigma,\\
  2(|w|-e^\sigma)/\overline{w}&\text{if }w\in A(e^\sigma,e^\tau),\\
  2(e^\tau-e^\sigma)/\overline{w}&\text{if }|w|\ge e^\tau
 \end{cases},\quad\text{and}\\
 W_{\sigma,\tau}(w)=\frac{1}{w^2}\int_0^{|w|}2r\cdot\ind_{(e^\sigma,e^\tau)}(r)\rd r
=\begin{cases}
  0&\text{if }|w|\le e^\sigma,\\
  (|w|^2-e^{2\sigma})/w^2&\text{if }w\in A(e^\sigma,e^\tau),\\
  (e^{2\tau}-e^{2\sigma})/w^2&\text{if }|w|\ge e^\tau
 \end{cases},
\end{gather*}
where $\ind$ denotes the indicator function.

Let $f\in\bC(z)$ be a rational function on $\bP^1$ of degree $d>1$,
and we denote by $\Lip(f)\ge 1$ the Lipschitz constant of $f$ 
as a selfmap of $\bP^1$ equipped with the Fubini-Study metric.

Pick any $n\in\bN$. Setting
\begin{gather*}
 u_n:=u_{\sigma,\tau}\circ(f^n-\Id),\quad U_n:=U_{\sigma,\tau}\circ(f^n-\Id),
 \quad\text{and}\quad W_n:=W_{\sigma,\tau}\circ(f^n-\Id)\quad\text{on }\bC,
\end{gather*}
we have $u_n(\bC)\subset[0,\tau-\sigma]$, $|U_n|\le2$, and $|W_n|\le1$ on $\bC$.
On $\bC\cap((f^n-\Id)^{-1}(A(e^\sigma,e^\tau)))$, we compute
\begin{gather}
 \partial_{\overline{z}}W_n
 =\partial_{\overline{z}}\biggl(\frac{|f^n-\Id|^2-e^{2\sigma}}{(f^n-\Id)^2}\biggr)
 =\frac{(f^n-\Id)\overline{(f^n)'-1}}{(f^n-\Id)^2}
 =\frac{\overline{(f^n)'-1}}{f^n-\Id},\notag\\
\begin{aligned}
  2\partial_z u_n&=2\partial_z(\tau-\log|f^n-\Id|)\\
 &=-\frac{(f^n)'-1}{f^n-\Id}
 =\frac{(f^n)'\overline{(f^n)'-1}+1-|(f^n)'|^2}{f^n-\Id}\\
 &=
\bigl(\partial_{\overline{z}}W_n\bigr)
\cdot (f^n)'
-\frac{|(f^n)'|^2-1}{f^n-\Id},
\end{aligned}  \quad\text{and}\label{eq:zderiv}\\
\partial_z U_n=\partial_z\biggl(\frac{2(|f^n-\Id|-e^\sigma)}{\overline{f^n-\Id}}\biggr)
 =\frac{2}{\overline{f^n-\Id}}\frac{\overline{f^n-\Id}\bigl((f^n)'-1\bigr)}{2|f^n-\Id|}
 =\frac{(f^n)'-1}{|f^n-\Id|},\quad\text{so that}\notag\\
\begin{aligned}
  \Re\bigl((1+(f^n)')\partial_{\overline{z}}\overline{U_n}\bigr)
 &=\Re\bigl((1+(f^n)')\overline{\partial_z U_n}\bigr)
 =\frac{\Re\bigl((1+(f^n)')(\overline{(f^n)'}-1)\bigr)}{|f^n-\Id|}\\
 &=\frac{\Re\bigl(|(f^n)'|^2-1+\overline{(f^n)'}-(f^n)'\bigr)}{|f^n-\Id|}
 =\frac{|(f^n)'|^2-1}{|f^n-\Id|}.
\end{aligned}\label{eq:Uderiv}
\end{gather}
Noting that 
\begin{multline*}
 (1-|(f^n)'|^2)_+=(1+|(f^n)'|)(1-|(f^n)'|)_+
 =(1+|(f^n)'|)\cdot\ind_{((f^n)')^{-1}(\bD)}\cdot(1-|(f^n)'|)\\
 \le 2\cdot\ind_{((f^n)')^{-1}(\bD)}\cdot\bigl|1-|(f^n)'|\bigr|
 \le 2\cdot\ind_{((f^n)')^{-1}(\bD)}\cdot|(f^n)'-1|
\quad\text{on }\bC 
\end{multline*}
and that $|x|=2x_+-x$ for every $x\in\bR$,
by \eqref{eq:zderiv} twice and \eqref{eq:Uderiv}, on $\bC\cap((f^n-\Id)^{-1}(A(e^\sigma,e^\tau)))$,
\begin{align}
 \bigl|2\partial_z u_n-(\partial_{\overline{z}}W_n)\cdot(f^n)'\bigr|
 &=\frac{\bigl||(f^n)'|^2-1\bigr|}{|f^n-\Id|}
 =\frac{2(1-|(f^n)'|^2)_+-(1-|(f^n)'|^2)}{|f^n-\Id|}\notag\\
 &\le 2\frac{2\cdot\ind_{((f^n)')^{-1}(\bD)}\cdot|(f^n)'-1|}{|f^n-\Id|}
 +\Re\bigl((1+(f^n)')\partial_{\overline{z}}\overline{U_n}\bigr)\notag\\
 &=4\cdot\ind_{((f^n)')^{-1}(\bD)}\cdot|2\partial_z u_n|
 +\Re\bigl((1+(f^n)')\partial_{\overline{z}}\overline{U_n}\bigr).\label{eq:real}
\end{align}

For every bounded domain $\Omega$ having piecewise smooth boundary such that
$f^n(\overline{\Omega})\subset\bC$ and that $(f^n)'(\Omega)\subset\overline{\bD}_2$
and every $\bR$-valued harmonic function $g$ on a neighborhood of $\overline{\Omega}$,
by \eqref{eq:byparts}, we have
\begin{gather*}
 \int_\Omega \bigl((f^n)'\cdot 2\partial_{\overline{z}}g\bigr)\partial_{\overline{z}}W_n\,m_2
 =\frac{1}{2i}\int_{\partial\Omega}W_n\bigl((f^n)'\cdot 2\partial_{\overline{z}}g\bigr)\,\rd z
 -\int_\Omega W_n\bigl((f^n)'\cdot 2\partial_{\overline{z}}^2g\bigr)\,m_2
\end{gather*}
and
\begin{multline*}
 \int_\Omega \bigl((1+(f^n)')|2\partial_{\overline{z}}g|\bigr)\partial_{\overline{z}}\overline{U_n}\,m_2
 =\frac{1}{2i}\int_{\partial\Omega}\overline{U_n}\bigl((1+(f^n)')|2\partial_{\overline{z}}g|\bigr)\,\rd z\\
 -\int_\Omega\overline{U_n}\bigl((1+(f^n)')\partial_{\overline{z}}(|2\partial_{\overline{z}}g|)\bigr)\,m_2.
\end{multline*}
Hence, noting that $\partial_z u_n=\partial_{\overline{z}}W_n=\partial_{\overline{z}}\overline{U_n}=0$ $m_2$-a.e.\ on $\bC\setminus((f^n-\Id)^{-1}(A(e^\sigma,e^\tau)))$ and recalling $|W_n|\le 1$, and $|U_n|\le 2$, by \eqref{eq:real}, \eqref{eq:byparts}, and \eqref{eq:partial}, we compute
\begin{align}
 &\biggl|\Re\int_\Omega(2\partial_z u_n)\cdot(2\partial_{\overline{z}}g)\,m_2\biggr|
 -4\int_{\Omega\cap(((f^n)')^{-1}(\bD))}|2\partial_z u_n|\cdot|2\partial_{\overline{z}}g|\,m_2\notag\\
 \le&\biggl|\Re\int_\Omega\bigl((f^n)'\cdot 2\partial_{\overline{z}}g\bigr)\partial_{\overline{z}}W_n\,m_2\biggr|
 +\Re\int_\Omega\bigl((1+(f^n)')|2\partial_{\overline{z}}g|\bigr)\partial_{\overline{z}}\overline{U_n}\,m_2\notag\\
 \le&\frac{1}{2}\int_{\partial\Omega}\Bigl(|W_n|\cdot|(f^n)'|+|U_n|\cdot|1+(f^n)'|\Bigr)|2\partial_{\overline{z}}g|\,|\rd z|\notag\\
 &+\int_\Omega|W_n|\cdot|(f^n)'|\cdot|2\partial_{\overline{z}}^2g|\,m_2
 +\int_\Omega|U_n|\cdot|1+(f^n)'|\cdot\bigl|\partial_{\overline{z}}(|2\partial_{\overline{z}}g|)\bigr|\,m_2\notag\\
 \le&\int_{\partial\Omega}\Bigl(|W_n|+\frac{1}{2}(1+2)|U_n|\Bigr)|2\partial_{\overline{z}}g|\,|\rd z|
 +\int_\Omega\Bigl(2|W_n|+(1+2)|U_n|\frac{1}{2}\Bigr)|2\partial_{\overline{z}}^2g|\,m_2\notag\\
\le&\int_{\partial\Omega}\Bigl(|W_n|+\frac{3}{2}|U_n|\Bigr)|2\partial_{\overline{z}}g|\,|\rd z|
 +5\int_\Omega|2\partial_{\overline{z}}^2g|\,m_2,\label{eq:localized}
\end{align}
and moreover, using the Cauchy-Schwarz inequality, 
\begin{multline}
 \int_{\Omega\cap(((f^n)')^{-1}(\bD))}|2\partial_z u_n|\cdot|2\partial_{\overline{z}}g|\,m_2\\
 \le\sqrt{\biggl(\int_{\bC\cap(((f^n)')^{-1}(\bD))}|2\partial_z u_n|^2\,m_2\biggr)\cdot
 \biggl(\int_{\Omega\cap((f^n-\Id)^{-1}(A(e^\sigma,e^\tau)))\cap(((f^n)')^{-1}(\bD))}|2\partial_{\overline{z}}g|^2\,m_2\biggr)},\label{eq:schwarz}
\end{multline} 
and by \eqref{eq:zderiv} and change of variables,
\begin{multline}
 \int_{\bC\cap(((f^n)')^{-1}(\bD))}|2\partial_z u_n|^2\,m_2
 =\int_{\bC\cap((f^n-\Id)^{-1}(A(e^\sigma,e^\tau)))\cap(((f^n)')^{-1}(\bD))}
 \frac{|(f^n)'-1|^2}{|f^n-\Id|^2}\,m_2\\
 =\int_{A(e^\sigma,e^\tau)}
 \frac{\#\{z\in\bC:f^n(z)-z=w\text{ and }|(f^n)'(z)|<1\}}{|w|^2}\,m_2(w).\label{eq:energy}
\end{multline}

\section{Local proximity estimates between $f^n$ and $\Id$}\label{sec:rotation}
Let $f$ and $D$ be as in Theorem \ref{th:increment}, and
recall the normalization there.
Let $\Phi$ be a conformal map from the open unit disk or an open round annulus
centered at $0$ of finite modulus in $\bC$ onto $D$ so that $f(\Phi(w))=\Phi(e^{2\pi i\alpha}w)$ 
on the domain of $\Phi$.

\subsection{Green functions and Robin constants}\label{sec:green}
There is a topological open disk $U$ in $\bP^1$ containing $K_R$ such that for every $k\in\bN$,
by the Riemann-Hurwitz formula, there are
exactly $d^k$ inverse branches on $U$ of $f^k$, the 
images under which of $\operatorname{Int} K_R$ are real analytic Jordan domains
relatively compact in $\bD_R$.
For every $j\in\bN\cup\{0\}$, we have
\begin{gather*}
 \Delta g_{Z_j}=-\delta_{z_0}\quad\text{on }\bP^1\setminus Z_j,
\end{gather*}
where $\Delta=4\partial_z\partial_{\overline{z}}$ is the generalized Laplacian.
The function $g_{Z_j}$ on $\bP^1$ strongly upper semicontinuous near $z_0$ is continuous on $\bP^1\setminus\{z_0\}$ and $g_{Z_j}\equiv 0$ on $Z_j$. 
Noting that 
$\bD_r(z_0)\subset D\subset\bP^1\setminus Z_{j+1}\subset\bP^1\setminus Z_j\subset\bD_{2R}(z_0)$, 
by the monotonicity of Green functions, we have
\begin{gather}
 \frac{1}{2\pi}\log^+\frac{r}{|\cdot-z_0|}\le g_{Z_{j+1}}\le g_{Z_j}\le\frac{1}{2\pi}\log^+\frac{2R}{|\cdot-z_0|},
\quad\text{so that}\quad \frac{\log r}{2\pi}\le\gamma_{j+1}\le\gamma_j\le\frac{\log(2R)}{2\pi}.\label{eq:robin}
\end{gather}
For every $j\in\bN\cup\{0\}$ and every $t\ge 0$, set
\begin{gather*}
 Z_j(t):=\Bigl\{g_{Z_j}\le\frac{t}{2\pi}\log\frac{2R}{r}\Bigr\}.
\end{gather*}
For every $j\in\bN\cup\{0\}$ and every $t\ge 0$, the Green function for $Z_j(t)$ is
\begin{gather*}
 g_{Z_j(t)}=\max\biggl\{g_{Z_j}-\frac{t}{2\pi}\log\frac{2R}{r},0\biggr\}.
\end{gather*}
In terms of 
the harmonic measure $\mu_{Z_j(t)}=\Delta g_{Z_j(t)}+\delta_{z_0}$ 
on $\bP^1$ of $Z_j(t)$ with pole $z_0$, we have
\begin{gather}
g_{Z_j(t)}=\frac{1}{2\pi}\int_{\partial Z_j(t)}
\log\biggl|\frac{\cdot-\zeta}{\cdot-z_0}\biggr|\mu_{Z_j(t)}(\zeta)\text{ on }\bP^1,\quad\text{so that}\quad
\gamma_j=\frac{1}{2\pi}\int_{\partial Z_j}\log|z_0-\zeta|\mu_{Z_j}(\zeta).\label{eq:Riesz}
\end{gather}
By integration by parts for the compactly supported Lipschitz function $g_{Z_j}-g_{Z_{j+1}(t)}$ on $\bC$, which is harmonic on $\bP^1\setminus Z_{j+1}(t)$, we have
\begin{multline}
 \int_{Z_{j+1}(t)\setminus Z_j}|2\partial_{\overline{z}}g_{Z_j}|^2m_2
 \le\int_{\bP^1}|2\partial_{\overline{z}}(g_{Z_j}-g_{Z_{j+1}(t)})|^2m_2\\
 =4\int_{\bP^1}\bigl(\partial_z(g_{Z_j}-g_{Z_{j+1}(t)})\bigr)\cdot\bigl(\partial_{\overline{z}}(g_{Z_j}-g_{Z_{j+1}(t)})\bigr)m_2\\
 =-\int_{\bP^1}(g_{Z_j}-g_{Z_{j+1}(t)})\Delta(g_{Z_j}-g_{Z_{j+1}(t)})
 =-\int_{\bP^1}(g_{Z_j}-g_{Z_{j+1}(t)})(\mu_{Z_j}-\mu_{Z_{j+1}(t)})\\
 =-0+\int_{Z_{j+1}(t)}(g_{Z_j}-g_{Z_{j+1}(t)})\,\rd\mu_{Z_{j+1}(t)}
 =(g_{Z_j}-g_{Z_{j+1}(t)})(z_0)
 =\gamma_j-\gamma_{j+1}+\frac{t}{2\pi}\log\frac{2R}{r}.\label{eq:twosided}
\end{multline}

\subsection{Large denominators}\label{sec:largedenom}

For every $j\in\bN$, set
\begin{gather*}
 \epsilon_j:=q_j^{-1/3}\in(0,1]\quad\text{and}\quad
 N_j:=\biggl\lfloor\frac{q_{j+1}^{1/4}}{q_j}\biggr\rfloor\in\bN\cup\{0\},
\end{gather*}
and if $N_j\in\bN$, set $s_j:=N_j^{-\epsilon_j/2}>0$.
Fix $c_1>0$ to be specified later, and set
\begin{gather*}
 J_0:=\bigl\{j\in\bN:N_j\ge\exp(c_1q_j^{2/3})\bigr\}, 
\end{gather*}
which is possibly empty.
For every $j\in J_0$, we have
\begin{gather}
 \frac{1}{4}\log q_{j+1}\ge\log N_j\ge c_1q_j^{2/3}=c_1\epsilon_j^{-2},
\quad\text{so that}\quad \log\frac{1}{s_j}=\frac{\epsilon_j}{2}\log N_j\ge\frac{c_1}{2\epsilon_j}.\label{eq:logN}
\end{gather}
In particular,
$N_j\to\infty$ and $s_j\to 0$
as $j\to\infty$ in $J_0$.

\subsection{Estimates on $\bP^1\setminus(Z_{j+1}(\epsilon_j))$}

Fix
\begin{gather*}
 C:=\max\biggl\{2R,
2\pi\cdot\max_{w\in\Phi^{-1}(\overline{\bD}_r(z_0)),\,t\in\bR}|w\Phi'(e^{it}w)|\biggr\}.
\end{gather*}
For every $z=\Phi(w)\in\overline{\bD}_r(z_0)$ and any 
$j,k\in\bN$, by \eqref{eq:convergents}, we have
\begin{multline}
 |f^{kq_j}(z)-z|=\bigl|\Phi(e^{2\pi ik(q_j\alpha-p_j)}w)-\Phi(w)\bigr|
 =\biggl|\int_0^{2\pi k(q_j\alpha-p_j)}ie^{it}w\Phi'(e^{it}w)\,\rd t\biggr|\\
 \le Ck|q_j\alpha-p_j|<\frac{Ck}{q_{j+1}},
\quad\text{that is},\quad 
(f^{kq_j}-\Id)(\bD_r(z_0))\subset\bD_{Ck/q_{j+1}}.\label{eq:rotation}
\end{multline}
Fix any $j\in J_0$ and any $k\in\{1,\ldots, N_j\}$. Then
 \begin{gather}
 kq_j\le N_jq_j\le q_{j+1}^{1/4}<q_{j+1}\label{eq:ktimes}
 \end{gather}
 and, for every $z\in\bP^1\setminus Z_{j+1}$, we have
 \begin{gather*}
 \{z,f^{kq_j}(z)\}\subset\bP^1\setminus K_R=\bD_R\quad\text{so}\\
 |f^{kq_j}(z)-z|\le |f^{kq_j}(z)|+|z|<2R,\quad \text{that is,}\quad
 (f^{kq_j}-\Id)(\bP^1\setminus Z_{j+1})\subset\bD_{2R}.
 \end{gather*}
 By \eqref{eq:rotation}, \eqref{eq:ktimes}, and \eqref{eq:robin}, we have
 \begin{gather*}
 0>\log\frac{|f^{kq_j}-\Id|}{C}
 -\frac{2\pi g_{Z_{j+1}}}{\log(2R/r)}\log\frac{k}{q_{j+1}}
 \le
 \begin{cases}
 \displaystyle\log\frac{k}{q_{j+1}}-\frac{\log(2R/r)}{\log(2R/r)}\log\frac{k}{q_{j+1}}
 =0 & \text{on }\partial\bD_r(z_0),\\
 \displaystyle\log\frac{2R}{C}+0\le 0 &\text{on }\partial Z_{j+1}.
 \end{cases}
 \end{gather*}
 Hence by the maximum principle for subharmonic functions,
 \eqref{eq:rotation}, and \eqref{eq:ktimes} again,
 for every $1\le k\le N_j$, on $\bP^1\setminus(Z_{j+1}(\epsilon_j))$, we have
 \begin{multline*}
 \log\frac{|f^{kq_j}-\Id|}{C}
 \le
 \begin{cases}
 \displaystyle\log\frac{k}{q_{j+1}} & \text{on }\overline{\bD}_r(z_0),\\
 \displaystyle\frac{2\pi g_{Z_{j+1}}}{\log(2R/r)}\log\frac{k}{q_{j+1}} 
& \text{on }\bP^1\setminus\bigl(Z_{j+1}(\epsilon_j)\cup\overline{\bD}_r(z_0)\bigr)
 \end{cases}
 \le\epsilon_j\log\frac{k}{q_{j+1}}\\
\le\epsilon_j\log\frac{N_j}{(N_jq_j)^4}
 \le-3\epsilon_j\log N_j=6\log s_j<0;
\end{multline*}
in particular,
\begin{gather}
 \bigcup_{k=0}^{N_j}(f^{kq_j}-\Id)\Bigl(\bP^1\setminus\bigl(Z_{j+1}(\epsilon_j)\bigr)\Bigr)\subset\bD_{Cs_j^6}.\label{eq:many}
\end{gather} 

\subsection{Estimates near $Z_j$}
Set
 \begin{gather*}
 J_1:=\left\{j\in J_0:
 \begin{gathered}
 \epsilon_j<\frac{1}{3},\,\, \epsilon_j\log\frac{2R}{r}<\log 2,\,\,
 2s_j<r,\,\, Cs_j^3<1,\,\, \frac{C}{(N_jq_j)^4}<N_j^{-1},\,\, 32s_j<\frac{1}{2},\\
 8\sqrt{s_j}\biggl(4+\frac{1}{1-\sqrt{s_j}}\biggr)<\frac{1}{2},\quad\text{and}\quad
\Lip(f)^{q_j^{1/4}}4s_j<\dist_{\FS}(K_R,\bP^1\setminus D_{-1})
 \end{gathered}
 \right\},
 \end{gather*}
 so that $\#(J_0\setminus J_1)<\infty$; indeed, by \eqref{eq:logN}, we also have
 \begin{gather*}
\Lip(f)^{q_j^{1/4}} 4s_j
\le 4\exp\biggl(\frac{\epsilon_j^{1/4}\log\Lip(f)-c_1/2}{\epsilon_j}\biggr)\to 0
 \quad\text{as }j\to\infty\text{ in }J_0.
 \end{gather*}
For every $j\in J_1$, by \eqref{eq:robin}, 
$2\pi g_{Z_{j+1}}(z)\ge\log(r/|z-z_0|)\ge\log 2$ on $\overline{\bD}_{r/2}(z_0)\setminus\{z_0\}$, 
so that
\begin{gather*}
 \bD_{s_j}(z_0)
\subset\bD_{r/2}(z_0)\Subset\bP^1\setminus Z_{j+1}(\epsilon_j).
\end{gather*}

Pick any $j\in J_1$ and any $z\in Z_j\cap\bC$.
Then there is a unique $\ell\in\{0,\ldots,\lfloor q_j^{1/4}\rfloor\}$
 such that $f^\ell(z)\in K_R$, and then noting that
 \begin{gather*}
 \diam_{\FS}\bigl(f^\ell(\overline{\bD}_{2s_j}(z))\bigr)
 \le\Lip(f^\ell)\diam_{\FS}\bigl(\overline{\bD}_{2s_j}(z)\bigr)
 \le \Lip(f)^{q_j^{1/4}}2\cdot 2s_j<\dist_{\FS}(K_R,\bP^1\setminus D_{-1}),
 \end{gather*}
we have
$f^\ell\bigl(\overline{\bD}_{2s_j}(z)\bigr)\subset D_{-1}$, and in turn
$f^{q_j}(\overline{\bD}_{2s_j}(z))\subset f^{q_j-\ell}(D_{-1})=D\subset\bC$.
Hence for every $w\in\overline{\bD}_{s_j}(z)
\subset\overline{\bD}_{2s_j}(z)\subset\bC\setminus D$, 
$|f^{q_j}(w)-w|\ge |f^{q_j}(w)-z|-|w-z|>2s_j-s_j=s_j>2s_j^3$, that is,
\begin{gather}
(f^{q_j}-\Id)\bigl(\overline{\bD}_{s_j}(z)\bigr)\subset\bC\setminus\overline{\bD}_{2s_j^3}.\label{eq:collars}
\end{gather}

\subsection{Estimates on $F_j$}

For every $j\in J_1$, let us first define a domain $F_j\subset\bC$. Recalling the choice of $\bD_r(z_0)$, 
by \eqref{eq:rotation},
\begin{multline}
 \bigl(\overline{\bD}_{2s_j}(z_0)\setminus\{z_0\}\bigr)
 \cap f^{q_j}\bigl(\Crit(f^{q_j})\cup\{\infty\}\bigr)=\emptyset\quad\text{and}\\
 \sup_{\overline{\bD}_{s_j}(z_0)}|f^{q_j}-\Id|\le\frac{C}{q_{j+1}}\le\frac{C}{(N_jq_j)^4}<N_j^{-1}<s_j^3,\label{eq:pole}
\end{multline}
so in particular that noting also $s_j^2<s_j$, there is the domain
\begin{multline*}
F_j:=\text{the component containing }\partial\bD_{s_j}(z_0)\text{ of}\\
\Bigl(\bC\setminus
\bigcup_{w\in\Crit(f^{q_j})\cup\{\infty\}}\overline{\bD}_{s_j^2}(f^{q_j}(w))\Bigr)
\cap\bigl((f^{q_j}-\Id)^{-1}\bigl(\bD_{2s_j^3}\bigr)\bigr)\quad\text{in }\bC;
\end{multline*}
then also by \eqref{eq:collars},
\begin{gather}
F_j\Subset\bC\setminus\biggl(\bigcup_{z\in Z_j\cap\bC}\overline{\bD}_{s_j}(z)\biggr)\subset\bD_R.\label{eq:mild}
\end{gather}

Pick any $j\in J_1$ and any $z\in F_j$. Then noting that $|f^{q_j}(z)-z|<2s_j^3<s_j^2/4$,
we have $\bD_{s_j^2/2}(f^{q_j}(z))\subset\bD_{3s_j^2/4}(z)\subset\bD_{s_j^2}(z)\subset\bC\setminus 
(f^{q_j}(\Crit(f^{q_j})\cup\{\infty\}))$,
and then there is a local holomorphic inverse function $\phi_j$ on $\bD_{s_j^2/2}(f^{q_j}(z))$ of $f^{q_j}$ such that $\phi_j(f^{q_j}(z))=z$.
By the Koebe $1/4$ theorem and the inverse function theorem, we have
$\bD_{\rho_j}(z)\subset \bD_{s_j^2/(8|(f^{q_j})'(z)|)}(z)=\bD_{(s_j^2/2)|\phi_j'(f^{q_j}(z))|/4}(z)\subset\phi_j(\bD_{s_j^2/2}(f^{q_j}(z)))$,
where 
$\rho_j=\rho_{j,z}:=s_j^2/(8(1+|(f^{q_j})'(z)-1|))$, 
so that
$f^{q_j}\bigl(\bD_{\rho_j}(z)\bigr)\subset\bD_{s_j^2/2}\bigl(f^{q_j}(z)\bigr)$; then
$\sup_{\bD_{\rho_j}(z)}|f^{q_j}-\Id|
 \le\sup_{w\in\bD_{\rho_j}(z)}\bigl(|f^{q_j}(w)-f^{q_j}(z)|+|f^{q_j}(z)-z|+|w-z|\bigr)
 \le s_j^2/2+2s_j^3+\rho_j<s_j^2$, that is,
\begin{gather*}
 (f^{q_j}-\Id)\bigl(\overline{\bD}_{\rho_j}(z)\bigr)\subset\bD_{s_j^2}.
\end{gather*}
Since the domain $F_j$ contains $\partial\bD_{s_j}(z_0)$
and $s_j>\rho_j$,
there is $y\in F_j\cap(\partial\bD_{\sqrt{s_j}\rho_j}(z))$. Then
by Cauchy's integral formula for $f^{q_j}-\Id$, we have
\begin{multline*}
 \biggl|(f^{q_j})'(z)-\frac{f^{q_j}(y)-f^{q_j}(z)}{y-z}\biggr|
 =\frac{1}{2\pi}\biggl|\int_{\partial\bD_{\rho_j}(z)}(f^{q_j}(\zeta)-\zeta)
 \biggl(\frac{1}{(\zeta-z)^2}-\frac{1}{(\zeta-y)(\zeta-z)}\biggr)\rd\zeta\biggr|\\
 =\frac{|y-z|}{2\pi}\biggl|\int_{\partial\bD_{\rho_j}(z)}
 \frac{f^{q_j}(\zeta)-\zeta}{(\zeta-z)^2(\zeta-y)}\rd\zeta\biggr|
 \le\frac{\sqrt{s_j}\rho_j}{2\pi}\frac{2\pi\rho_j\sup_{\bD_{\rho_j}(z)}|f^{q_j}-\Id|}{\rho_j^2(\rho_j-\sqrt{s_j}\rho_j)}
 <\frac{\sqrt{s_j}s_j^2}{\rho_j(1-\sqrt{s_j})},
\end{multline*}
and in turn
\begin{align*}
 |(f^{q_j})'(z)-1|
 &\le\frac{2\sup_{F_j}|f^{q_j}-\Id|}{\sqrt{s_j}\rho_j}
 +\frac{s_j^2\sqrt{s_j}}{\rho_j(1-\sqrt{s_j})}
 \le\frac{4s_j^3}{\sqrt{s_j}\rho_j}+\frac{s_j^2\sqrt{s_j}}{\rho_j(1-\sqrt{s_j})}\\
 &=\frac{s_j^2\sqrt{s_j}}{\rho_j}\biggl(4+\frac{1}{1-\sqrt{s_j}}\biggr)
 =(1+|(f^{q_j})'(z)-1|)\cdot 8\sqrt{s_j}\biggl(4+\frac{1}{1-\sqrt{s_j}}\biggr),
\end{align*}
which also yields
\begin{gather}
 (f^{q_j})'(F_j)\subset\bD_1(1).\label{eq:mildderiv}
\end{gather}

\subsection{Estimates on $F_j\setminus(Z_{j+1}(\epsilon_j))$}
Now we specify $c_1>2\log(6e)$,
and set $c_2:=6e$, $c_3:=64$, and 
\begin{gather*}
 J_2:=\biggl\{j\in J_1:2Cc_2^{\lceil 3/\epsilon_j\rceil-1}s_j^3<\frac{1}{2}
\quad\text{and}\quad 2Cs_j^6+8CN_js_j^5(c_3s_j)^{\lceil 3/\epsilon_j\rceil}<1\biggr\},
\end{gather*}
so that $\#(J_1\setminus J_2)<\infty$; indeed, as $j\to\infty$ in $J_1$,
\begin{gather*}
\begin{cases}
 \displaystyle c_2^{\lceil 3/\epsilon_j\rceil-1}s_j^3\le c_2^{3/\epsilon_j}N_j^{-3\epsilon_j/2}
 \le\exp\biggl(\frac{3\log c_2-3c_1/2}{\epsilon_j}\biggr)\to 0\quad\text{and}\\
 \displaystyle N_js_j^5(c_3s_j)^{\lceil 3/\epsilon_j\rceil}\le c_3^{3/\epsilon_j+1}N_j^{1-\epsilon_j \lceil 3/\epsilon_j\rceil/2}
 \le c_3^{3/\epsilon_j+1}N_j^{-1/2}\le c_3\exp\biggl(\frac{3\log c_3}{\epsilon_j}-\frac{c_1}{2\epsilon_j^2}\biggr)\to 0.
\end{cases}
\end{gather*}

Pick any $j\in J_2$ and any $z\in F_j\setminus Z_{j+1}(\epsilon_j)$,
so that 
\begin{gather}
 (f^{q_j}-\Id)\bigl(\overline{\bD}_{s_j^2/16}(z)\bigr)
\subset(f^{q_j}-\Id)\bigl(\overline{\bD}_{\rho_{j,z}}(z)\bigr)\subset\bD_{s_j^2}.\label{eq:small}
\end{gather}
For every $y\in\overline{\bD}_{s_j^3}(z)\setminus(Z_{j+1}(\epsilon_j))$, 
using the maximum modulus principle for holomorphic functions,
\begin{gather*}
 \sup_{w\in\bD_{s_j^3}(y)\setminus\{y\}}\biggl|\frac{f^{q_j}(w)-w-(f^{q_j}(y)-y)}{w-y}\biggr|
 \le\frac{2}{s_j^3}\sup_{\overline{\bD}_{2s_j^3}(z)}|f^{q_j}-\Id|,
\end{gather*}
and then also by \eqref{eq:many}, 
\begin{multline}
 |f^{q_j}(y)-y|=\frac{1}{N_j}\biggl|\bigl(f^{N_jq_j}(y)-y\bigr)-\sum_{k=0}^{N_j-1}
\Bigl(f^{kq_j}\bigl(f^{q_j}(y)\bigr)-f^{kq_j}(y)-(f^{q_j}(y)-y)\Bigr)\biggr|\\
 \le\frac{1}{N_j}\sup_{k\in\{0,\ldots,N_j\}}|f^{kq_j}(y)-y|
\cdot\biggl(1+\sum_{k=0}^{N_j-1}\frac{2}{s_j^3}
\sup_{\overline{\bD}_{2s_j^3}(z)}|f^{q_j}-\Id|\biggr)
 \le Cs_j^6\cdot\biggl(
\frac{1}{N_j}+\frac{2}{s_j^3}\cdot\sup_{\overline{\bD}_{2s_j^3}(z)}|f^{q_j}-\Id|\biggr).\label{eq:upper}
\end{multline}
Since the domain $\bP^1\setminus(Z_{j+1}(\epsilon_j))$ 
contains $\overline{\bD}_{s_j}(z_0)$, 
the radius of which is $s_j>s_j^3$,
we set $y_0:=z$ and take $y_\ell\in(\partial\bD_{\ell s_j^3/(\lceil 3/\epsilon_j\rceil-1)}(z))\setminus Z_{j+1}(\epsilon_j)$, $\ell\in\{1,\ldots,\lceil 3/\epsilon_j\rceil-1\}$, so that by \eqref{eq:upper},
\begin{gather*}
 \max_{\ell\in\{0,\ldots,\lceil 3/\epsilon_j\rceil-1\}}|f^{q_j}(y_\ell)-y_\ell|
 \le Cs_j^6\cdot\biggl(\frac{1}{N_j}+\frac{2}{s_j^3}\cdot\sup_{\overline{\bD}_{2s_j^3}(z)}|f^{q_j}-\Id|\biggr).
\end{gather*}
On the other hand, for every $w\in\overline{\bD}_{2s_j^3}(z)$, using \eqref{eq:small}, 
\begin{multline*}
 \biggl|(f^{q_j}(w)-w)\cdot 1-\sum_{\ell=0}^{\lceil 3/\epsilon_j\rceil-1}
\Bigl((f^{q_j}(y_\ell)-y_\ell)\prod_{m\in\{0,\ldots,\lceil 3/\epsilon_j\rceil-1\}\setminus
\{\ell\}}\frac{w-y_m}{y_\ell-y_m}\Bigr)\biggr|\\
 =\biggl|\int_{\partial\bD_{s_j^2/16}(z)}\frac{f^{q_j}(\zeta)-\zeta}{\zeta-w}\prod_{\ell=0}^{\lceil 3/\epsilon_j\rceil-1}\frac{w-y_\ell}{\zeta-y_\ell}
\frac{\rd\zeta}{2i\pi}\biggr|
 \le \frac{s_j^2}{16}\cdot\frac{\sup_{\overline{\bD}_{s_j^2/16}(z)}|f^{q_j}-\Id|}{s_j^2/16-2s_j^3}
 \biggl(\frac{(2+1)s_j^3}{s_j^2/16-s_j^3}\biggr)^{\lceil 3/\epsilon_j\rceil}\\
 \le\frac{s_j^2}{1-32s_j}\biggl(\frac{16\cdot 3s_j}{1-16s_j}\biggr)^{\lceil 3/\epsilon_j\rceil}
 \le \frac{s_j^2}{1-16\cdot(1/32)}\cdot\biggl(\frac{16\cdot 3s_j}{1-8\cdot(1/32)}\biggr)^{\lceil 3/\epsilon_j\rceil}\le
2s_j^2(64s_j)^{\lceil 3/\epsilon_j\rceil},
\end{multline*}
and in turn also using the binomial expansion and Stirling's formula,
\begin{multline*}
 \sup_{\overline{\bD}_{2s_j^3}(z)}|f^{q_j}-\Id|\\
\le 
\max_{\ell\in\{0,\ldots,\lceil 3/\epsilon_j\rceil-1\}}|f^{q_j}(y_\ell)-y_\ell|
\sum_{\ell=0}^{\lceil 3/\epsilon_j\rceil-1}
\prod_{m\in\{0,\ldots,\lceil 3/\epsilon_j\rceil-1\}\setminus\{\ell\}}
\frac{3s_j^3(\lceil 3/\epsilon_j\rceil-1)}{s_j^3|\ell-m|}
+2s_j^2(c_3s_j)^{\lceil 3/\epsilon_j\rceil}\\
 \le\bigl(3(\lceil 3/\epsilon_j\rceil-1)\bigr)^{\lceil 3/\epsilon_j\rceil-1}
\max_{\ell\in\{0,\ldots,\lceil 3/\epsilon_j\rceil-1\}}|f^{q_j}(y_\ell)-y_\ell|\\
\cdot\sum_{\ell=0}^{\lceil 3/\epsilon_j\rceil-1}\frac{1}{\ell!\cdot(\lceil 3/\epsilon_j\rceil-(\ell+1))!}
+2s_j^2(c_3s_j)^{\lceil 3/\epsilon_j\rceil}\\
 =\frac{\bigl(3(\lceil 3/\epsilon_j\rceil-1)\bigr)^{\lceil 3/\epsilon_j\rceil-1}}{(\lceil 3/\epsilon_j\rceil-1)!}
\max_{\ell\in\{0,\ldots,\lceil 3/\epsilon_j\rceil-1\}}|f^{q_j}(y_\ell)-y_\ell|
\sum_{\ell=0}^{\lceil 3/\epsilon_j\rceil-1}\binom{\lceil 3/\epsilon_j\rceil-1}{\ell}
+2s_j^2(c_3s_j)^{\lceil 3/\epsilon_j\rceil}\\
 \le\frac{\bigl(3(\lceil 3/\epsilon_j\rceil-1)\bigr)^{\lceil 3/\epsilon_j\rceil-1}\cdot 2^{\lceil 3/\epsilon_j\rceil-1}}{((\lceil 3/\epsilon_j\rceil-1)/e)^{\lceil 3/\epsilon_j\rceil-1}}
\max_{\ell\in\{0,\ldots,\lceil 3/\epsilon_j\rceil-1\}}|f^{q_j}(y_\ell)-y_\ell|
+2s_j^2(c_3s_j)^{\lceil 3/\epsilon_j\rceil}\\
 = c_2^{\lceil 3/\epsilon_j\rceil-1}\cdot\max_{\ell\in\{0,\ldots,\lceil 3/\epsilon_j\rceil-1\}}|f^{q_j}(y_\ell)-y_\ell|
+2s_j^2(c_3s_j)^{\lceil 3/\epsilon_j\rceil}.
\end{multline*}
Hence 
\begin{gather*}
 \sup_{\overline{\bD}_{2s_j^3}(z)}|f^{q_j}-\Id|
\le 2(1-2Cc_2^{\lceil 3/\epsilon_j\rceil-1}s_j^3)\sup_{\overline{\bD}_{2s_j^3}(z)}|f^{q_j}-\Id|
\le 2Cc_2^{\lceil 3/\epsilon_j\rceil-1}s_j^6/N_j
+4s_j^2(c_3s_j)^{\lceil 3/\epsilon_j\rceil}, 
\end{gather*}
and in turn by \eqref{eq:upper} again,
\begin{multline*}
 |f^{q_j}(z)-z|
 \le Cs_j^6\cdot\biggl(\frac{1}{N_j}
+\frac{2}{s_j^3}\cdot\Bigl(\frac{2Cc_2^{\lceil 3/\epsilon_j\rceil-1}s_j^6}{N_j}+4s_j^2(c_3s_j)^{\lceil 3/\epsilon_j\rceil}\Bigr)\biggr)\\
 \le\frac{Cs_j^6(1+4Cc_2^{\lceil 3/\epsilon_j\rceil-1}s_j^3)+8CN_js_j^5(c_3s_j)^{\lceil 3/\epsilon_j\rceil}}{N_j}
 <\frac{2Cs_j^6+8CN_js_j^5(c_3s_j)^{\lceil 3/\epsilon_j\rceil}}{N_j}<N_j^{-1},
\end{multline*}
so that
\begin{gather}
 (f^{q_j}-\Id)\Bigl(F_j\setminus\bigl(Z_{j+1}(\epsilon_j)\bigr)\Bigr)\subset\bD_{N_j^{-1}}.\label{eq:propagation}
\end{gather}

\section{Proof of Theorem \ref{th:increment}}

We continue the argument from Section \ref{sec:rotation}.

\subsection{The domain of integration}
Pick any $j\in J_2$. Recalling \eqref{eq:mild} and \eqref{eq:mildderiv}, 
by change of variables and Fubini's theorem, we have
\begin{multline*}
\frac{2\pi R^2}{s_j^3}\cdot m_1\biggl(\Bigl\{t\in(s_j^3,2s_j^3):\int_{F_j\cap(f^{q_j}-\Id)^{-1}(\partial\bD_t)}|\rd z|>\frac{2\pi R^2}{s_j^3}\Bigr\}\biggr)
 \le
 \int_{s_j^3}^{2s_j^3}\int_{F_j\cap(f^{q_j}-\Id)^{-1}(\partial\bD_t)}|\rd z|\,\rd t\\
 =\int_{s_j^3}^{2s_j^3}\int_{\partial\bD_t}\sum_{z\in F_j\cap(f^{q_j}-\Id)^{-1}(w)}
\frac{|\rd w|}{|(f^{q_j})'(z)-1|}
\rd t
 =\int_{A(s_j^3,2s_j^3)}\sum_{z\in F_j\cap(f^{q_j}-\Id)^{-1}(w)}\frac{m_2(w)}{|(f^{q_j})'(z)-1|}\\
 =\int_{F_j\cap(f^{q_j}-\Id)^{-1}(A(s_j^3,2s_j^3))}|(f^{q_j})'-1|m_2\le\pi R^2,
\end{multline*}
and then also by the $\#\Crit(f^{q_j}-\Id)<\infty$,
there is $t_j\in(s_j^3,2s_j^3)$ such that
$(\partial\bD_{t_j})\cap((f^{q_j}-\Id)(\Crit(f^{q_j}-\Id)))=\emptyset$ and that
\begin{gather}
 \int_{F_j\cap(f^{q_j}-\Id)^{-1}(\partial\bD_{t_j})}|\rd z|
 \le\frac{2\pi R^2}{s_j^3}.\label{eq:length}
\end{gather}
Fix also a generic $r_j\in(s_j^2,2s_j^2)$ such that 
no two in the finite family $\cC_j$ of round circles $\partial\bD_{r_j}(w)$ in $\bC$, 
$w\in(f^{q_j}(\Crit(f^{q_j})\cup\{\infty\}))\cap\bC$, are tangent,
that the intersection of any three in this circle family $\cC_j$ is empty,
that the intersection of any circle in $\cC_j$ and
the rational lemniscate $(f^{q_j}-\Id)^{-1}(\partial\bD_{t_j})$ is transversal,
and that the intersection of any two circles in $\cC_j$ and $(f^{q_j}-\Id)^{-1}(\partial\bD_{t_j})$ is empty.
Recalling \eqref{eq:pole} and the definition of $F_j$, we indeed have
the domain 
\begin{multline*}
F_j':=\text{the component containing }\partial\bD_{s_j}(z_0)\text{ of}\\
\biggl(F_j\setminus\bigcup_{w\in f^{q_j}(\Crit(f^{q_j})\cup\{\infty\})}\overline{\bD}_{r_j}(w)\biggr)\cap\bigl((f^{q_j}-\Id)^{-1}\bigl(\bD_{t_j}\bigr)\bigr)\quad\text{in }\bC,
\end{multline*}
and set $\Omega_j:=F_j'\setminus\overline{\bD}_{s_j}(z_0)$;
then $\partial\Omega_j$ is piecewise real analytic and,
also recalling \eqref{eq:mild} and $K_R\subset Z_j$, we have
\begin{gather*}
 \Omega_j\Subset F_j\setminus\{z_0\}\subset\bP^1\setminus\bigl(Z_j\cup\{z_0\}\bigr),\quad\text{and}\quad
 \Omega_j\subset\bigcap_{\zeta\in\{z_0\}\cup(\partial Z_j)}A(\zeta,s_j,2R).
\end{gather*}
Then, differentiating the integral representation \eqref{eq:Riesz} of $g_{Z_j}$, we have
\begin{gather*}
 2\partial_zg_{Z_j}(z)=\frac{1}{2\pi}\biggl(\int_{\partial Z_j}\frac{\mu_{Z_j}(\zeta)}{z-\zeta}-\frac{1}{z-z_0}\biggr)\quad\text{and}\quad
 2\partial_z^2g_{Z_j}(z)=\frac{1}{2\pi}\biggl(\frac{1}{(z-z_0)^2}-\int_{\partial Z_j}\frac{\mu_{Z_j}(\zeta)}{(z-\zeta)^2}\biggr)
\end{gather*}
on $\bC\setminus(Z_j\cup\{z_0\})$,
so in particular, also by \eqref{eq:mild},
\begin{gather}
 |2\partial_{\overline{z}}g_{Z_j}|=|2\partial_zg_{Z_j}|
 \le\frac{1}{2\pi s_j}\biggl(\int_{\partial Z_j}\mu_{Z_j}+1\biggr)
 =\frac{1+1}{2\pi s_j}=\frac{1}{\pi s_j}\quad\text{on }\overline{\Omega_j},\label{eq:Greenderiv}
\end{gather}
and moreover, for every $\zeta\in\{z_0\}\cup\partial Z_j$, 
\begin{gather*}
 \int_{\Omega_j}\frac{m_2(z)}{|z-\zeta|^2}
 \le\int_{A(\zeta,s_j,2R)}\frac{m_2(z)}{|z-\zeta|^2}
 =2\pi\int_{s_j}^{2R}\frac{t\rd t}{t^2}=2\pi\log\frac{2R}{s_j}.
\end{gather*}
Hence noting that $|2\partial_{\overline{z}}^2g_{Z_j}|=|2\partial_{\overline{z}}(\overline{\partial_zg_{Z_j}})|=|2\overline{\partial_z^2g_{Z_j}}|=|2\partial_z^2g_{Z_j}|$
and recalling $s_j=N_j^{-\epsilon_j/2}$, by Fubini's theorem, we also have
\begin{multline*}
 \int_{\Omega_j}|2\partial_{\overline{z}}^2g_{Z_j}|\,m_2
 \le\frac{1}{2\pi}\biggl(\int_{\Omega_j}\frac{m_2(z)}{|z-z_0|^2}
 +\int_{\partial Z_j}\biggl(\int_{\Omega_j}\frac{m_2(z)}{|z-\zeta|^2}\biggr)\mu_{Z_j}(\zeta)\biggr)\\
 \le 2\frac{1}{2\pi}\cdot 2\pi\log\frac{2R}{s_j}
 =2\log(2R)-2\log(s_j)
 =2\log(2R)+\epsilon_j\log N_j.
\end{multline*}

\subsection{Integration along $\partial\Omega_j$}
Pick $j\in J_2$, and set $\sigma<\tau$ in $\bR$ and $n\in\bN$
in Section \ref{sec:estimates} as 
\begin{gather*}
 n=q_j,\quad \sigma=-\log N_j,\quad\text{and}\quad \tau=-(\log N_j)/2,\\
 \text{and then}\quad e^\sigma=N_j^{-1}=s_j^{2/\epsilon_j}<e^\tau=N_j^{-1/2}=s_j^{1/\epsilon_j}<s_j^3<t_j,
\end{gather*}
and recall $u_n,U_n,W_n$ on $\bC$ are the pullbacks under $f^n-\Id$
of $u_{\sigma,\tau},U_{\sigma,\tau},W_{\sigma,\tau}$ on $\bP^1$, respectively.

Recalling $\Omega_j\subset F_j\setminus Z_j$ and \eqref{eq:propagation}, we have
$\Omega_j\cap((f^{q_j}-\Id)^{-1}(A(N_j^{-1},N_j^{-1/2})))
 \subset(F_j\setminus Z_j)\cap\bigl(f^{q_j}-\Id\bigr)^{-1}(\bC\setminus\bD_{N_j^{-1}})
 \subset Z_{j+1}(\epsilon_j)\setminus Z_j$,
and recalling \eqref{eq:pole}, $(f^{q_j}-\Id)(\partial\bD_{s_j}(z_0))\subset\bD_{N_j^{-1}}=\bD_{e^\sigma}$,
so that on $\partial\bD_{s_j}(z_0)$,
$u_{q_j}=\tau-\sigma=(\log N_j)/2$ and $U_{q_j}=W_{q_j}=0$. 

Using the Green theorem, we have
\begin{gather*}
 \frac{2}{i}\int_{\partial\bD_{s_j}(z_0)}\partial_{\overline{z}}g_{Z_j}\,\rd\overline{z}
 =-(4\partial_z\partial_{\overline{z}}g_{Z_j})\bigl(\bD_{s_j}(z_0)\bigr)
=-(\Delta g_{Z_j})\bigl(\bD_{s_j}(z_0)\bigr)=\delta_{z_0}\bigl(\bD_{s_j}(z_0)\bigr)=1,
\end{gather*}
and in turn also by \eqref{eq:mild},
\begin{multline}
 \frac{\log N_j}{2}
 =2\Im\int_{\partial\bD_{s_j}(z_0)}u_{q_j}\partial_{\overline{z}}g_{Z_j}\,\rd\overline{z}
 =4\Re\int_{\Omega_j}(\partial_z u_{q_j})\cdot\bigl(\partial_{\overline{z}}g_{Z_j}\bigr)\,m_2
 +2\Im\int_{(\partial\Omega_j)\setminus(\partial\bD_{s_j}(z_0))}u_{q_j}\partial_{\overline{z}}g_{Z_j}\,\rd\overline{z}\\
 \le 4\biggl|\Re\int_{\Omega_j}\partial_z u_{q_j}\partial_{\overline{z}}g_{Z_j}\,m_2\biggr|
 +\int_{(\partial\Omega_j)\setminus(\partial\bD_{s_j}(z_0))}u_{q_j}|2\partial_{\overline{z}}g_{Z_j}|\,|\rd z|.\label{eq:boundaryflux}
\end{multline}
We note that
\begin{gather*}
 (\partial\Omega_j)\setminus(\partial\bD_{s_j}(z_0))
 \subset\biggl(\bigcup_{\Gamma\in\cC_j}\Gamma\biggr)\cup\bigl(F_j\cap(f^{q_j}-\Id)^{-1}(\partial\bD_{t_j})\bigr),
\end{gather*}
that
\begin{multline}
 \int_{(\partial\Omega_j)\cap(\bigcup_{\Gamma\in\cC_j}\Gamma)}|\rd z|
 \le\sum_{\Gamma\in\cC_j}\int_{\Gamma}|\rd z|
 = \#\Bigl(f^{q_j}\bigl(\Crit(f^{q_j})\cup\{\infty\}\bigr)\cap\bC\Bigr)\cdot(2\pi r_j)\\
\le\bigl(R(f^{q_j})+1\bigr)\cdot 2\pi\cdot 2s_j^2,\label{eq:outer}
\end{multline}
and that on the rational lemniscate $(f^{q_j}-\Id)^{-1}(\partial\bD_{t_j})$,
\begin{multline}
 u_{q_j}=0 \quad\text{and}\\
\Bigl(|W_{q_j}|+\frac{3}{2}|U_{q_j}|\Bigr)
 =\frac{N_j^{-1}-N_j^{-2}}{t_j^2}+\frac{3}{2}\cdot\frac{2(N_j^{-1/2}-N_j^{-1})}{t_j}
 \le\Bigl(\frac{N_j^{-1/2}}{s_j^3}+3\Bigr)\frac{N_j^{-1/2}}{s_j^3}
 <\frac{4N_j^{-1/2}}{s_j^3}.
\label{eq:inner}
\end{multline}
Hence by \eqref{eq:Greenderiv}, \eqref{eq:outer}, \eqref{eq:inner},
\eqref{eq:length}, we have
\begin{multline*}
 \frac{1}{\log N_j}
 \int_{(\partial\Omega_j)\setminus(\partial\bD_{s_j}(z_0))}
 \Bigl(u_{q_j}+|W_{q_j}|+\frac{3}{2}|U_{q_j}|\Bigr)|2\partial_{\overline{z}}g_{Z_j}|\,|\rd z|\\
 \le\frac{1}{\log N_j}\frac{1}{\pi s_j}
 \biggl(\biggl(\frac{\log N_j}{2}+1+\frac{3}{2}\cdot 2\biggr)\bigl(R(f^{q_j})+1\bigr)4\pi s_j^2
 +\frac{4N_j^{-1/2}}{s_j^3}\frac{2\pi R^2}{s_j^3}\biggr)\\
 =4\biggl(\frac{1}{2}+\frac{4}{\log N_j}\biggr)\bigl(R(f^{q_j})+1\bigr)s_j
 +\frac{8R^2}{\log N_j}N_j^{-1/2+7\epsilon_j/2}\to 0
\end{multline*}
as $j\to\infty$ in $J_2$, noting also 
$(R(f^{q_j})+1)s_j\le(q_jR(f)+1)s_j=(q_jR(f)+1)\exp(-\log(1/s_j))
\le(q_jR(f)+1)\exp(-c_1/(2\epsilon_j))
=(q_jR(f)+1)\exp(-c_1q_j^{1/3}/2)$ by \eqref{eq:logN};
set
\begin{gather*}
 J_3:=\left\{j\in J_2:
\begin{aligned}
  &\frac{5(2\log(2R)+\epsilon_j\log N_j)}{\log N_j}\\
 +&4\biggl(\frac{1}{2}+\frac{4}{\log N_j}\biggr)(R(f^{q_j})+1)s_j
 +\frac{8R^2}{\log N_j}N_j^{-1/2+7\epsilon_j/2}\le\frac{1}{4}
\end{aligned}
\right\},
\end{gather*}
so that $\#(J_2\setminus J_3)<\infty$.

\subsection{Estimate for $(\log N_j)/R(f^{q_j})$}
Pick any $j\in J_3$. For every $w\in\bC$, noting that $(f^{q_j}-w)'=(f^{q_j})'$,
by Fatou's finiteness theorem (see, e.g., \cite[Theorem 6.6, p.~6-4]{Milnor}), we have
$\#\{z\in\bC:f^{q_j}(z)-z=w\text{ and }|(f^{q_j})'(z)|<1\}
 \le R(f^{q_j}-w)=R(f^{q_j})$,
so that also by \eqref{eq:energy}, 
\begin{multline}
 \int_{\bC\cap(((f^{q_j})')^{-1}(\bD))}|2\partial_z u_{q_j}|^2m_2\\
 \le R(f^{q_j})\int_{A(N_j^{-1},N_j^{-1/2})}\frac{m_2(w)}{|w|^2}
 =R(f^{q_j})\cdot 2\pi\log\bigl(N_j^{-1/2+1}\bigr)
 =R(f^{q_j})\cdot \pi\log N_j.\label{eq:flux}
\end{multline}
Using that $U_{q_j}=W_{q_j}=0$ on $\partial\bD_{s_j}(z_0)$
and that $\Omega_j\cap((f^{q_j}-\Id)^{-1}(A(N_j^{-1},N_j^{-1/2})))
 \subset Z_{j+1}(\epsilon_j)\setminus Z_j$ mentioned at the beginning of the preceding subsection, 
we compute
\begin{multline*}
 \frac{\log N_j}{4}
 \le\frac{\log N_j}{2}
-\biggl(5\bigl(2\log(2R)+\epsilon_j\log N_j\bigr)
 +\int_{\partial\Omega_j\setminus\partial\bD_{s_j}(z_0)}
 \Bigl(u_{q_j}+|W_{q_j}|+\frac{3}{2}|U_{q_j}|\Bigr)|2\partial_{\overline{z}}g_{Z_j}|\,|\rd z|\biggr)\\
 \overset{\eqref{eq:boundaryflux}}{\le}
\biggl|\Re\int_{\Omega_j}(2\partial_z u_{q_j})\cdot(2\partial_{\overline{z}}g_{Z_j})\,m_2\biggr|
 +\int_{\partial\Omega_j\setminus\partial\bD_{s_j}(z_0)}u_{q_j}|2\partial_{\overline{z}}g_{Z_j}|\,|\rd z|\\
 -\int_{\partial\Omega_j\setminus\partial\bD_{s_j}(z_0)}
 \Bigl(u_{q_j}+|W_{q_j}|+\frac{3}{2}|U_{q_j}|\Bigr)|2\partial_{\overline{z}}g_{Z_j}|\,|\rd z|
 -5\int_{\Omega_j}|2\partial_{\overline{z}}^2g_{Z_j}|\,m_2\\
 =\biggl|\Re\int_{\Omega_j}(2\partial_z u_{q_j})\cdot(2\partial_{\overline{z}}g_{Z_j})\,m_2\biggr|
 -\int_{\partial\Omega_j}\Bigl(|W_{q_j}|+\frac{3}{2}|U_{q_j}|\Bigr)|2\partial_{\overline{z}}g_{Z_j}|\,|\rd z|
 -5\int_{\Omega_j}|2\partial_{\overline{z}}^2g_{Z_j}|\,m_2\\
 \overset{\eqref{eq:localized}}{\le}
 4\int_{\Omega_j\cap(((f^{q_j})')^{-1}(\bD))}
 |2\partial_z u_{q_j}|\cdot|2\partial_{\overline{z}}g_{Z_j}|\,m_2\\
 \overset{\eqref{eq:schwarz}}{\le}
 4\sqrt{\int_{\bC\cap(((f^{q_j})')^{-1}(\bD))}|2\partial_z u_{q_j}|^2m_2
 \cdot\int_{Z_{j+1}(\epsilon_j)\setminus Z_j}
 |2\partial_{\overline{z}}g_{Z_j}|^2m_2}\\
 \overset{\eqref{eq:flux}\&\eqref{eq:twosided}}{\le}
 4\Bigl(\pi R(f^{q_j})\log N_j\Bigr)^{1/2}\cdot
 \biggl(\gamma_j-\gamma_{j+1}+\frac{\epsilon_j}{2\pi}\log\frac{2R}{r}\biggr)^{1/2},
\end{multline*}
so that
\begin{gather}
 \frac{\log N_j}{R(f^{q_j})}\le 4^4\pi
 \biggl(\gamma_j-\gamma_{j+1}+\frac{\epsilon_j}{2\pi}\log\frac{2R}{r}\biggr).\label{eq:criticalvalues}
\end{gather}

\subsection{Estimate for $(\log q_{j+1})/q_j$}
For every $j\in\bN$, recalling $N_j=\lfloor q_{j+1}^{1/4}/q_j\rfloor\in\bN\cup\{0\}$, 
and the definition of $J_0$ in Subsection \ref{sec:largedenom}, we have
\begin{gather*}
 \frac{\log q_{j+1}}{4q_j}<\frac{\log(N_j+1)+\log q_j}{q_j}
 \le\frac{\log(2q_j)}{q_j}+
\begin{cases}
 \displaystyle\frac{\log N_j}{q_j}&\text{if }j\in J_0,\\
 c_1q_j^{-1/3}&\text{if }j\notin J_0.
 \end{cases}
\end{gather*}
Since $\#(J_0\setminus J_3)<\infty$, set
\begin{gather*}
 C_2:=\max\biggl(\Bigl\{c_1,4^4\pi R(f)\cdot\frac{1}{2\pi}\log\frac{2R}{r}\Bigr\}
 \cup\biggl\{\frac{\log N_j}{q_j^{2/3}}:j\in J_0\setminus J_3\biggr\}\biggr)<\infty.
\end{gather*}
For every $j\in J_3$, by \eqref{eq:criticalvalues} and $R(f^{q_j})\le q_jR(f)$, we have
\begin{multline*}
 \frac{\log N_j}{q_j}=\frac{R(f^{q_j})}{q_j}\cdot\frac{\log N_j}{R(f^{q_j})}
 \le 4^4\pi\frac{R(f^{q_j})}{q_j}
 \biggl(\gamma_j-\gamma_{j+1}+\frac{q_j^{-1/3}}{2\pi}\log\frac{2R}{r}\biggr)\\
 \le 4^4\pi\frac{R(f^{q_j})}{q_j}(\gamma_j-\gamma_{j+1})
 +4^4\pi R(f)\cdot\frac{1}{2\pi}\log\frac{2R}{r}\cdot q_j^{-1/3}
 \le 4^4\pi\frac{R(f^{q_j})}{q_j}(\gamma_j-\gamma_{j+1})+C_2q_j^{-1/3},
\end{multline*}
and for every $j\in J_0\setminus J_3$,
\begin{gather*}
 \frac{\log N_j}{q_j}=\frac{\log N_j}{q_j^{2/3}}\cdot q_j^{-1/3}\le C_2q_j^{-1/3}.
\end{gather*}
Hence also recalling $c_1\le C_2$ and the non-increasingness of $(\gamma_j)$ in \eqref{eq:robin},
we obtain \eqref{eq:increment} for every $j\in\bN$. \qed

\begin{acknowledgement}
 This research was partially supported by JSPS Grant-in-Aid for Scientific Research (C), 23K03129, and
by the Research Institute for Mathematical Sciences,
an International Joint Usage/Research Center at Kyoto University.
\end{acknowledgement}

\end{document}